\documentclass[11pt,a4paper]{article}
\usepackage[margin=1in]{geometry}
\usepackage{amsmath,amssymb}
\usepackage{amsthm}
\usepackage{booktabs}
\usepackage{multirow}
\usepackage{array}
\usepackage{graphicx}
\usepackage{float}
\usepackage{algorithm}
\usepackage{algpseudocode}
\usepackage[numbers,sort&compress]{natbib}
\usepackage{hyperref}
\usepackage{cleveref}
\usepackage{bm}
\hypersetup{colorlinks=true, linkcolor=blue, citecolor=blue, urlcolor=blue}

\graphicspath{{figs/}{./}}

\newtheorem{theorem}{Theorem}[section]

\newtheorem{corollary}[theorem]{Corollary}

\newtheorem{remark}[theorem]{Remark}
\newtheorem{definition}[theorem]{Definition}

\begin{document}
\title{ Devaney Chaos in One-Dimensional Linear Transport Equations with Variable Coefficients and Spatial Domains}

\author{Hongbo Zeng$^a$\\
$^a$School of Mathematics and Statistics,\\
Changsha University of Science and Technology, Changsha, P.R. China.\\
Qigui Yang$^{b*}$\\
$^b$School of Mathematics,\\
 South China University of Technology, Guangzhou, P.R. China.\\
\textit{$^*$Corresponding author. Email:} qgyang@scut.edu.cn.}
\date{}

\maketitle

\begin{abstract}

This paper investigates Devaney chaos for the Cauchy problem of a one-dimensional first-order linear hyperbolic partial differential equation. By representing the solution operators as a $C_0$-semigroup, we establish rigorous criteria for chaos under various choices of coefficients and state spaces $L^p(I,\mathbb{C})$. First, for $a<0$ and $b>-a$, we provide the necessary and sufficient condition for the existence of chaos on $L^p([0,-b/a],\mathbb{C})$, whereas the $C_0$-semigroup is never chaotic on $L^p([0,+\infty),\mathbb{C})$. For $a>0$ and $b\ge0$, we show that chaos on $L^p([0,+\infty),\mathbb{C})$ occurs if and only if $b>0$ and $c>a/p$. These two parameter regimes were not
fully resolved analytically in [Zhu and Yang, Chaos for one-dimensional linear hyperbolic partial differential equations with variable coefficients, J. Math. Phys.(2025)]. Furthermore, we establish criteria for Devaney chaos for arbitrary real coefficients on the whole real line, finite intervals, and half-lines.  These results provide a unified characterization of Devaney chaos for a class of linear transport equations and  reveal the essential dependence of chaotic behavior on both the coefficients and the state space.

\end{abstract}


\medskip

\section{Introduction}

The discovery of chaos and the development of chaos theory are regarded as among the most significant scientific advances of the last century. Chaotic dynamics have attracted considerable attention in nonlinear science and have found applications in various fields, including the natural sciences and humanities (see, for example, \cite{a1,a2,a3}). Although chaos is commonly associated with nonlinear phenomena, it can also arise in linear dynamical systems when the underlying space is infinite-dimensional, whereas it cannot occur in finite-dimensional autonomous linear systems. Both discrete and continuous linear dynamical systems can exhibit chaotic behavior. In the discrete setting, Godefroy and Shapiro \cite{a4} investigated Devaney chaos for bounded linear operators. In the continuous setting, Desch et al. \cite{a5} established a sufficient condition for a $C_0$-semigroup of bounded linear operators to be chaotic. For further developments in linear chaos, we refer the reader to \cite{a6,a7,a8,a19} and the references therein.

The theory of chaos in finite-dimensional dynamical systems has been well-developed and includes both discrete maps and systems of ordinary differential equations. This theory has led to important applications in physics, chemistry, biology, and engineering. However, for a long period of time, there was no theory of chaos for partial differential equations (PDEs).  Currently, an effective approach is to reduce the chaotic dynamics of linear PDEs to that of $C_0$-semigroups, which has been widely employed in the study of parabolic and hyperbolic PDEs. It is now well known that the solutions of these equations can be represented in
terms of $C_0$-semigroups \cite{a9}. The development of criteria for chaotic operator semigroups provides a way to study evolution equations through their associated solution operators.  This observation has motivated a substantial body of work
on PDEs. Conejero et al.\cite{a10,a11} proved the existence of Devaney chaos for the one-dimensional hyperbolic heat and bioheat
PDEs. Zhu and Yang \cite{a12} established a sufficient condition for a multi-dimensional second-order linear hyperbolic PDE to exhibit Devaney chaos. Besides, in \cite{a8}, Zhu and Yang  studied Devaney chaos of Cauchy problem for one-dimensional linear hyperbolic PDEs with variable coefficients $\{{(a,b)\mid b\ge 0 \text{ and } (a,b)\neq(0,0)}\}$ and  established  several necessary and sufficient conditions for the existence of chaos  in
$\{{(a,b)\mid a< 0 \text{ and } 0\le b\le -a\}}\cup \{{(a,b)\mid a= 0 \text{ and } b>0\}}$ by proving the chaotic dynamics of $C_0$-semigroups deduced from this system, and for the remaining parameter regimes, they provided numerical simulations  to verify chaos but did not establish a rigorous mathematical proof of chaos.

The general one-dimensional linear transport equation
\begin{equation*}
 u_t+v(x,t)u_x=q(x,t)u+f(x,t)
\end{equation*}
is a fundamental model in the study of
evolutionary PDEs. It describes the
transport of quantities along characteristic curves and arises in
various applications, including fluid transport, population dynamics,
and other advection-dominated processes. Despite their relatively
simple linear structure, transport equations can exhibit rich
dynamical behavior when their solutions are considered as trajectories
in infinite-dimensional function spaces. In particular, the study of
chaos in linear PDEs provides an important
connection between the theory of PDEs and
linear dynamical systems.
A closely related family is the von Foerster-Lasota type equation
\begin{equation*}
 u_t=\rho(x)u_x+f(x,u),
\end{equation*}
which  is considered as a mathematical model to
describe the population of cells \cite{a12a}. The choice $\rho(x)=b$ and $f(x,u)=0$ gives the constant-velocity transport equation \cite{a13}. Even for linear cases, some sufficient conditions for chaotic dynamics have only been established when  $\rho(x)=b$ or $\rho(x)=ax$ \cite{a14,a15}.  For equations with nonlinear spatially dependent coefficients, a linearization of the transport coefficient provides a natural motivation for considering affine coefficients of the form $ax+b$, which provide a tractable extension of constant-velocity transport and allow the transport speed to vary with position. This choice is mathematically significant since the associated characteristic flow can be determined explicitly, making it possible to derive the corresponding solution semigroup and investigate its dynamical properties. Moreover, the additional reaction term $cu$ describes linear growth or decay, and its interaction with the transport mechanism may substantially influence the existence of chaotic dynamics. These features make affine-velocity transport equations a natural framework for examining how the coefficients and the underlying spatial domain jointly determine Devaney chaos.

Motivated by these considerations, Zhu and Yang \cite{a8} studied the following Cauchy problem for the
one-dimensional first-order linear transport equation 
\begin{equation}\label{eq:affine}
\begin{cases}
 u_t(x,t)=(ax+b)u_x(x,t)+cu(x,t),\\
 u(x,0)=\varphi(x),
\end{cases}
\end{equation}
 where $a,c\in\mathbb R$, $b\geq0$, $a^2+b^2\neq0$ and $x\in [0,+\infty)$. The coefficient $ax+b$ represents an affine transport velocity,
whereas the term $cu$ describes linear growth or decay. The equation
is a first-order linear hyperbolic PDE with variable coefficients whose characteristic flow can be determined explicitly. Nevertheless, the existence of a chaotic solution semigroup depends not only on the parameters but also on the interval $I$ and the associated state space $L^p(I,\mathbb C)$, $1\le p<+\infty$. Throughout, we consider the semigroup defined by the characteristic formula on intervals preserved by that formula. Note that if $a=b=0$, the  equation \eqref{eq:affine} is transformed into a linear ODE, whose solution semigroup does not exhibit Devaney chaos. Thus, the question of whether chaos can occur in linear PDEs remains to be explored \cite{a8}.  Based on the values of the parameters $a$ and $b$, Zhu and Yang \cite{a8} distinguished four parameter regimes:
\begin{equation*}
\begin{aligned}
    &\textbf{Case 1:}\quad a<0,\quad 0\leq b\leq -a;  &\textbf{Case 2:}\quad a=0,\quad b>0;\\
    &\textbf{Case 3:}\quad a<0,\quad b>-a;  &\textbf{Case 4:}\quad a>0,\quad b\geq 0. 
\end{aligned}
\end{equation*}
For the first two regimes, they obtained analytical results on specified state spaces. For the latter two, they also investigated numerical approximations and indicators of irregular dynamics. Since numerical behavior of a discretization does not by itself establish Devaney chaos for the infinite-dimensional solution semigroup, a rigorous analysis of the remaining regimes is desirable.

The main objective of this paper is to establish rigorous criteria
for Devaney chaos in the Cauchy problem \eqref{eq:affine} and to
clarify the relationship between the coefficients and the choice of
state space. First, we provide the rigorous mathematical proofs for parameter regimes of case 3 and case 4, which were not fully resolved analytically in \cite{a8}.  More precisely, for Case 3, we characterize Devaney chaos on the finite
interval $[0,-b/a]$ and prove the absence of hypercyclicity on the positive half-line. For  Case 4, we establish a necessary and sufficient condition for
Devaney chaos on the positive half-line when $b>0$ but the solution semigroup is never Devaney chaotic when $b=0$.

Furthermore, we extend the investigation to arbitrary real coefficients $a,b,c$ and consider the Cauchy problem on the whole real line, finite intervals, and half-lines. By combining characteristic representations, invariant-domain arguments, generator eigenvector criteria, weighted translation semigroups, and norm estimates, we establish criteria for the existence of Devaney chaos in these settings. In particular, our results reveal that the existence of chaotic dynamics is determined not only by the coefficients of the equation but also by the geometry of the spatial domain and the associated $L^p$-state space. From a theoretical
viewpoint, this paper provides a unified operator-theoretic framework for
understanding chaotic dynamics in a class of linear hyperbolic
PDEs and clarifies how the geometry of
the spatial domain affects the existence of dense orbits and
periodic points. From a methodological viewpoint, it illustrates
how explicit characteristic formulas, semigroup conjugacies, and
spectral criteria can be combined to establish rigorous
necessary and sufficient conditions, rather than relying solely
on numerical evidence. These results also provide a basis for
further investigations of chaotic dynamics in more general transport equations and in coupled evolution systems.

The remainder of this paper is organized as follows. Section 2
introduces the necessary definitions, semigroup criteria, and
preliminary results. The Devaney chaos for the
parameter regimes corresponding to Cases 3 and 4 will be given in Section 3.
Section 4 investigates Devaney chaos for arbitrary real
coefficients on the whole real line, half-lines, and finite
intervals.

\section{Preliminaries}

In this section, we mainly recall some concepts and results, which will be used later in this paper.

Let $X$ be a Banach space with norm $\|\cdot\|_X$, and let $\mathcal L(X)$ denote its bounded linear operators. For a linear operator $A$, denote its point spectrum by $\sigma_p(A)$. Write $\mathbb Z_+=\{1,2,\ldots\}$ and $\mathbb N=\mathbb Z_+\cup\{0\}$. For an interval $I\subseteq\mathbb R$ and $1\leq p<+\infty$, set
\begin{equation*}
 L^p(I,\mathbb C)=\left\{f:I\to\mathbb C:\int_I|f(x)|^p\,dx<+\infty\right\},\qquad
 \|f\|_p=\left(\int_I|f(x)|^p\,dx\right)^{1/p},
\end{equation*}
where functions are identified almost everywhere. It is noted that the singleton set $\{a\}$ has Lebesgue measure zero, thus $L^p((\alpha,\beta),\mathbb C)\cong L^p([\alpha,\beta],\mathbb C)$,
and hence, only considering that $I$ is a closed interval in remaining sections of the paper. 

For a positive measurable weight $\nu$, define

\begin{equation*}
 L^p_\nu(I,\mathbb C)=\left\{g:I\to\mathbb C:\int_I|g(x)\nu(x)|^p\,dx<+\infty\right\},\quad
 \|g\|_{p,\nu}=\left(\int_I|g(x)\nu(x)|^p\,dx\right)^{1/p}.
\end{equation*}

The weight hypotheses used for the translation-semigroup criterion are:
\begin{align}
 &\nu(x)>0\quad(x\in I),\label{eq:F1}\\
 &\nu(x)\leq M e^{\theta t}\nu(x+t)\quad(x,x+t\in I,\ t>0),\label{eq:F2}
\end{align}
for some constants $M\geq1$ and $\theta\in\mathbb R$.

\begin{definition}[$C_0$-semigroup \cite{a16}]
A family $(T_t)_{t\geq0}\subset\mathcal L(X)$ is a $C_0$-semigroup if
\begin{equation*}
 T_0=I,\qquad T_{t+s}=T_tT_s\quad(\forall s,t\geq0),\qquad
 \lim_{t\rightarrow0}\|T_tf-f\|_X=0\quad(\forall f\in X).
\end{equation*}
Its infinitesimal generator $A$ is given by
\begin{equation*}
 Af=\lim_{t\rightarrow0}\frac{T_tf-f}{t},\quad(\forall f\in D(A)), \qquad
 D(A)=\left\{f\in X:\lim_{t\rightarrow0}\frac{T_tf-f}{t}\text{ exists in }X\right\}.
\end{equation*}
\end{definition}

\begin{definition}\cite{a17}
A $C_0$-semigroup $(T_t)_{t\geq0}$ is hypercyclic if some $f\in X$ has a dense orbit $\{T_tf:t\geq0\}$. A vector $f\in X$ is periodic if $T_{t_0}f=f$ for some $t_0>0$. A $C_0$-semigroup $(T_t)_{t\geq0}$ is topologically mixing if for any pair $U,V$ of nonempty open sets of $X$, there exists
some $t_0\ge0$ such that $T_t(U)\cap V\neq\emptyset$ for any $t\ge t_0$.
\end{definition}

\begin{definition}[Devaney chaos \cite{a5}]
A $C_0$-semigroup  $(T_t)_{t\geq0}$ on $X$ is called Devaney chaotic when it is hypercyclic and its periodic points form a dense subset of $X$.
\end{definition}

\begin{theorem}[Desch--Schappacher--Webb eigenvector criterion \cite{a5}]\label{thm:dsw}
Let $Y$ be a separable Banach space, and let $A$ generate a $C_0$-semigroup $(T_t)_{t\geq0}$ on $Y$. Suppose an open set $\Omega\subseteq\sigma_p(A)$ intersects the imaginary axis and that, for each $\lambda\in\Omega$, there exists $w_\lambda\in\ker(\lambda I-A)$. Assume that for every $y^*\in Y^*$, the scalar function
$\lambda\to\langle w_\lambda,y^*\rangle$
is analytic on $\Omega$ and is identically zero only if $y^*=0$. Then $(T_t)_{t\geq0}$ is Devaney chaotic.
\end{theorem}

\begin{theorem}[Weighted translation criterion \cite{a15}]\label{thm:weighted}
Let $Y=L^p_\nu([0,+\infty),\mathbb C)$, where $\nu$ satisfies \eqref{eq:F1}--\eqref{eq:F2}, and let
\[
 (S_tg)(x)=g(x+t),\qquad t\geq0.
\]
The semigroup $(S_t)_{t\geq0}$ is Devaney chaotic if and only if, for every $\varepsilon>0$ and $\delta>0$, there exists $\ell>0$ such that
\begin{equation*}\label{eq:weight-criterion}
 \sum_{n=1}^{+\infty}\bigl[\nu(\delta+n\ell)\bigr]^p<\varepsilon.
\end{equation*}
\end{theorem}

Next, recall the model and characteristic  representation for the existence of Devaney chaos in the Cauchy problem for the one-dimensional linear transport equations with variable coefficients  

\begin{equation}\label{eq:cauchy}
\begin{cases}
 u_t(x,t)=(ax+b)u_x(x,t)+cu(x,t),& t\geq0,\ x\in I,\\
 u(x,0)=\varphi(x),&x\in I,
\end{cases}
\end{equation}
where the spatial domain $I\subseteq[0,+\infty)$($I\subseteq\mathbb R$ in general), $a,c\in\mathbb R$, $b\geq0$ ($b\in\mathbb R$ in general), and $a^2+b^2\neq0$.

The characteristic curves satisfy
\begin{equation}\label{eq:characteristic}
 \frac{dx(t)}{dt}=-(ax(t)+b),\qquad x(0)=x_0.
\end{equation}
Solving \eqref{eq:characteristic} gives
\begin{equation}\label{eq:char-solution}
 x(t)=\begin{cases}
 x_0e^{-at}+\dfrac ba(e^{-at}-1),&a\neq0,\\[2mm]
 x_0-bt,&a=0.
 \end{cases}
\end{equation}
Along a characteristic curve, the PDE implies
\begin{equation*}
 \frac{d}{dt}u(x(t),t)
 =u_t(x(t),t)+x'(t)u_x(x(t),t)
 =cu(x(t),t).
\end{equation*}
Consequently, the solution can be written as
\begin{equation}\label{eq:solution}
 u(x,t)=\begin{cases}
 e^{ct}\varphi\!\left(\dfrac{(ax+b)e^{at}-b}{a}\right),&a\neq0,\\[3mm]
 e^{ct}\varphi(x+bt),&a=0.
 \end{cases}
\end{equation}
Equivalently, $u(x,t)=e^{ct}\varphi(F_t(x))$, where the characteristic map
\begin{equation}\label{cha}
 F_t(x)=\begin{cases}
 e^{at}x+\dfrac ba(e^{at}-1),&a\neq0,\\[2mm]
 x+bt,&a=0.
 \end{cases}
\end{equation}


Let $X=L^p(I,\mathbb C)$, where $1\leq p<+\infty$ and $I=[0,+\infty)$ ($[\alpha, \beta], \mathbb R, (-\infty,0]$, respectively).  Let $(T_t)_{t\geq0}$ be the associated solution semigroup on $X$, that is, $(T_t)_{t\geq0}: X\rightarrow X$ is 
\begin{equation}\label{eq:semi}
(T_t\varphi)(x)=u(x,t),\quad x\in I,\quad t\geq0,
\end{equation}
where $u(x,t)$ is defined in (\ref{eq:solution}). By \ref{a8}, it is clear that $(T_t)_{t\geq0}$ is a $C_0$-semigroup whenever the characteristic maps preserve $I$, and its infinitesimal generator $A: D(A)\rightarrow X$  is expressed by 
$$(Af)(x)=(ax+b)f'(x)+cf(x). $$

Therefore, the system \eqref{eq:cauchy} is said to be Devaney chaotic on $X$ if and only if the $C_0$-semigroup $(T_t)_{t\geq0}$ is Devaney chaotic on $X$. In the following text, the system \eqref{eq:cauchy} corresponds to the $C_0$-semigroup $(T_t)_{t\geq0}$.

The parameter regimes from \cite{a8} are recalled in the Introduction. For comparison, we recall the following results of Zhu and Yang \cite{a8}.

\begin{theorem}\cite[Theorem 3.1]{a8}\label{th31}
Let $a<0$, $b=-a$ (or $b=0$), and $X=L^p([0,1],\mathbb{C})$. Then  the system \eqref{eq:cauchy} is Devaney chaotic on $X$
    if and only if $c>\frac{a}{p}$.
\end{theorem}

\begin{theorem}\cite[Theorem 3.2]{a8}\label{th32}
 Let $a<0$, $0<b<-a$, and $X=L^p([r,1],\mathbb{C})$, where $r=-\frac{b}{a}$. Then  the system \eqref{eq:cauchy} is Devaney chaotic on $X$
    if and only if $c>\frac{a}{p}$.
\end{theorem}

\begin{theorem}\cite[Theorem 3.3]{a8}\label{th33}
 Let $a=0$, $b>0$ and let $X=L^p([0,+\infty),\mathbb{C})$. Then  the system \eqref{eq:cauchy} is Devaney chaotic on $X$
    if and only if $c>\frac{a}{p}$.
\end{theorem}

\section{Devaney Chaos in Cases 3 and  4}

In this section, we give a rigorous mathematical proof of chaos in Cases 3 and  4, which were not fully resolved analytically in \cite{a8}. In particular, we establish necessary and
sufficient conditions for the existence of Devaney chaos in Cases 3 and  4 of the system \eqref{eq:cauchy}, where $I\subseteq [0,+\infty)$, $a,c\in\mathbb R$, $b\geq0$ and $a^2+b^2\neq0$. For Case 3: $ a<0, b>-a$, we respectively consider the Devaney chaos on the state space $X=L^p([0,-\frac{b}{a}],\mathbb{C})$ and  $X=L^p([0,+\infty),\mathbb{C})$.  For Case 4: $a>0, b\geq0$, we only consider the Devaney chaos on the state space $X=L^p([0,+\infty),\mathbb{C})$, since there is no Devaney chaos on any state space $X=L^p([\alpha,\beta],\mathbb{C})$ by the following Theorem \ref{thm:finite-interval} in Section 4.

\begin{theorem}
\label{thm:case3-chaos}
Let $a<0$, $b>-a$ and let $X=L^p([0,-\frac{b}{a}],\mathbb{C})$. Then  the system \eqref{eq:cauchy} is Devaney chaotic on $X$
    if and only if $c>\frac{a}{p}$.

\end{theorem}

\begin{proof}
Sufficiency.  We will proceed with the proof of sufficiency in four steps.

Step 1. We first construct the eigenvectors of the generator. Let $A$ be the infinitesimal generator  of $(T_t)_{t\geq0}$. Then 
$$Af(x)=(ax+b)f'(x)+cf(x).$$
Put $r=-\frac{b}{a}$, then we have
$$ax+b=a(x-r).$$
The eigenvalue equation $Af_\lambda=\lambda f_\lambda$ becomes
$$a(x-r)f_\lambda'(x)
=(\lambda-c)f_\lambda(x).$$
For $0\leq x<r$, its nonzero solutions are
$$f_\lambda(x)
=(r-x)^{(\lambda-c)/a}.$$

Step 2. We construct an open set of eigenvalues.
The  eigenfunction $f_\lambda$ belongs to $X$ if and only if
$$\int_0^r
(r-x)^{p(\operatorname{Re}\lambda-c)/a}\,dx
<\infty.$$
Hence the
integral  is finite precisely when
$$\frac{p(\operatorname{Re}\lambda-c)}{a}>-1.$$
Since $a<0$, this is equivalent to
$$\operatorname{Re}\lambda<c-\frac{a}{p}.$$
We therefore set
$$\Omega=
\left\{
\lambda\in\mathbb{C}:
\operatorname{Re}\lambda<c-\frac{a}{p}
\right\}.$$
Hence, the eigenfunction $f_\lambda\in X$ for every $\lambda\in\Omega$. Moreover, for every $\lambda\in\Omega$, we have 
$$Af_\lambda=\lambda f_\lambda.$$
Thus
$$\Omega\subseteq\sigma_p(A).$$
Since $c>a/p$, then
$$c-\frac{a}{p}>0.$$
Consequently,
$$\Omega\cap i\mathbb{R}\neq\varnothing.$$

Step 3. We will  verify the analyticity of the eigenvector family.
For every $\lambda\in\Omega$,
the mapping
$\lambda\to f_\lambda$
is analytic as an $X$-valued function on $\Omega$.
Indeed, for each $n\in \mathbb N$,
$$\frac{\partial^n f_\lambda(x)}{\partial\lambda^n}=\frac{(ln(r-x))^n}{a^n}(r-x)^{(\lambda-c)/a}.$$
Let $K$ be a compact subset of $\Omega$. There exists
$\varepsilon>0$ such that
$$\operatorname{Re}\lambda\leq c-\frac{a}{p}-\varepsilon,\qquad \lambda\in K.$$
Since $a<0$, the absolute values of the above derivatives
are bounded, uniformly for $\lambda\in K$, by a constant
multiple of
$$(r-x)^{-1/p+\varepsilon/|a|}
\bigl(1+|ln(r-x)|^n\bigr).$$
The majorant belongs to $L^p([0,r])$. Thus the derivatives are locally dominated
in $L^p$,  uniformly for $\lambda$ in compact subsets of $\Omega$.  The standard differentiation theorem for Banach-space-valued functions yields the analyticity of $\lambda\to f_\lambda$.

Step 4. We will show that  the family $\{f_\lambda:\lambda\in\Omega\}$
has dense linear span in $X$.
Suppose that $\xi\in X^*$ satisfies
$$\langle f_\lambda,\xi\rangle=0,
\qquad \lambda\in\Omega.$$
Let
$$\lambda_n=c+an
\qquad n\in \mathbb Z_+.$$
It is easy to see that $\lambda_n \in\Omega$ for all $n\in \mathbb Z_+$. For such $n\in \mathbb Z_+$,
$$f_{\lambda_n}(x)
=(r-x)^{(\lambda_n-c)/a}
=(r-x)^n.$$
It follows that
$$\langle (r-x)^n,\xi\rangle=0,
\qquad n\in \mathbb Z_+.$$
Besides, it is clear that the linear span 
$$\mathcal M=\operatorname{span}\{(r-x)^n:n\in \mathbb Z_+\},$$
 is dense in $X$. Therefore, $\xi=0$.

We have obtained that: (i) $\Omega$ is a nonempty connected open subset of
$\sigma_p(A)$; (ii) $\Omega\cap i\mathbb{R}\neq\varnothing$; (iii) the eigenvector family $\{f_\lambda:\lambda\in\Omega\}$ is analytic and has dense linear span in $X$.
 Theorem \ref{thm:dsw} now implies
that the $C_0$-semigroup $(T_t)_{t\geq0}$ is Devaney chaotic on $X$.


Necessity. Suppose that $c\le a/p$.  By the explicit representation of the solution semigroup, one can see
$$||T_t\varphi||_X^p=\int_0^r|(T_t\varphi)(x)|^pdx=e^{pct}\int_0^r
\left|\varphi\bigl(r+(x-r)e^{at}\bigr)\right|^pdx.$$

Let $y=r+(x-r)e^{at}$. Then
$dy=e^{at}dx$ and $dx=e^{-at}dy$.
Moreover, $x=0$
implies $y=r(1-e^{at})$, and $x=r$ corresponds to $y=r$. Therefore,
$$||T_t\varphi||_X^p=e^{(pc-a)t}\int_{r(1-e^{at})}^r|\varphi(y)|^pdy.$$
Note that $[{r(1-e^{at})},r]\subseteq [0,r]$, then 
$$\int_{r(1-e^{at})}^r|\varphi(y)|^pdy\le \int_{0}^r|\varphi(y)|^pdy.$$
Therefore 
\begin{equation*}
||T_t\varphi||_X^p\le e^{(pc-a)t}||\varphi||_X^p,
\end{equation*}
and hence
\begin{equation}\label{eq3}
||T_t\varphi||_X\le e^{(c-a/p)t}||\varphi||_X.
\end{equation}

If $c<a/p$, estimate (\ref{eq3}) gives
$$
||T_t\varphi||_X\le e^{(c-a/p)t}||\varphi||_X
\longrightarrow0
\quad\text{as }t\to +\infty.
$$

If $c=a/p$, the norm identity reduces to

$$
||T_t\varphi||_X^p=\int_{r(1-e^{at})}^r|\varphi(y)|^pdy.
$$

Since $a<0$,  the lower endpoint $r(1-e^{at})$  tends to $r$ as $t\to +\infty$.  The absolute continuity of the Lebesgue integral, applied to $|\varphi|^p\in L^1([0,r])$, yields
$$
\lim_{t\to+\infty}||T_t\varphi||_X^p=\lim_{t\to+\infty}\int_{r(1-e^{at})}^r|\varphi(y)|^pdy=0.
$$

Therefore, for every $\varphi\in X$,

$$
||T_t\varphi||_X\longrightarrow0
\quad\text{in }X\text{ as }t\to +\infty.
$$
Each orbit therefore converges to zero in $X$.  Since $X$ is an infinite-dimensional, such an orbit
cannot be dense in $X$. The $C_0$-semigroup is thus not hypercyclic and cannot be Devaney chaotic. 
\end{proof}

\begin{theorem}
\label{thm:nonchaos-halfline}
Let $a<0$, $b\geq0$,  and $X=L^p([0,+\infty),\mathbb{C})$.
 Then  the system \eqref{eq:cauchy} is not hypercyclic on $X$ for any $c\in\mathbb{R}$. Consequently,
it is not Devaney chaotic for any $c\in\mathbb{R}$.
\end{theorem}

\begin{proof}
Set
$r=-\frac{b}{a}\geq0.$
Since $a<0$, then \eqref{eq:solution} and \eqref{eq:semi} reduce
\begin{equation}\label{eq:halfline-semigroup-r}
(T_t\varphi)(x)
=
e^{ct}\varphi\bigl(r+e^{at}(x-r)\bigr).
\end{equation}

We use the restriction of the
$C_0$-semigroup to the invariant half-line $[r,+\infty)$.

We first construct an invariant factor semigroup. Let
$Y=L^p([r,+\infty),\mathbb{C})$,
and define the restriction operator
$P:X\longrightarrow Y$ by $(P\varphi)(x)=\varphi(x), x\geq r$.
Clearly, the operator $P$ is continuous and surjective.
Since $0<e^{at}\leq1$,  we have
$r+e^{at}(x-r)\geq r$ for any $x\geq r$ and $t\geq0$. Thus $[r,+\infty)$ is invariant
under the maps appearing in \eqref{eq:halfline-semigroup-r}.

Consequently, the operators
$$(S_tg)(x)
=
e^{ct}g\bigl(r+e^{at}(x-r)\bigr),
\qquad x\geq r,$$
define a $C_0$-semigroup on $Y$. By the definitions of $P$, $T_t$, and $S_t$, we have
\begin{equation}\label{eq:factor-identity}
PT_t=S_tP,\qquad t\geq0.
\end{equation}

Assume, for a contradiction, that $(T_t)_{t\geq0}$ is
hypercyclic on $X$. Then some $\varphi\in X$  satisfies
$$\overline{\{T_t\varphi:t\geq0\}}=X.$$
Since $P$ is continuous and surjective, we have
\begin{equation*}
\begin{aligned}
Y
&=P(X)\\
&=P\left(\overline{\{T_t\varphi:t\geq0\}}\right)\\
&\subseteq
\overline{\{PT_t\varphi:t\geq0\}}\\
&=
\overline{\{S_t(P\varphi):t\geq0\}}
\subseteq Y.
\end{aligned}
\end{equation*}
Therefore,
$$\overline{\{S_t(P\varphi):t\geq0\}}=Y,$$
which means that $(S_t)_{t\geq0}$ is hypercyclic on $Y$.

We show next that this is impossible.
Let $g\in Y$. A change of variables in the definition of $S_t$ gives
$$\|S_tg\|_Y^p=
\int_r^{+\infty}
\left|e^{ct}g\bigl(r+e^{at}(x-r)\bigr)\right|^p\,dx=
e^{pct}\int_r^{+\infty}
\left|g\bigl(r+e^{at}(x-r)\bigr)\right|^p\,dx.$$
Set
$$y=r+e^{at}(x-r).$$
Then
$$dy=e^{at}\,dx,\qquad dx=e^{-at}\,dy.$$
Moreover, $x=r$ corresponds to $y=r$, and $x\to+\infty$
implies $y\to+\infty$. Therefore,
$$\|S_tg\|_Y^p=e^{(pc-a)t}\int_r^{+\infty}|g(y)|^p\,dy=
e^{(pc-a)t}\|g\|_Y^p.$$
Further,
\begin{equation}\label{eq:factor-norm-identity}
\|S_tg\|_Y=e^{(c-a/p)t}\|g\|_Y.
\end{equation}

Denote
$$\gamma=c-\frac{a}{p}.$$
We distinguish the two possible signs of $\gamma$.

If $\gamma\leq0$.
By \eqref{eq:factor-norm-identity},
$$\|S_tg\|_Y=e^{\gamma t}\|g\|_Y\leq\|g\|_Y\qquad(t\geq0).$$
Thus every orbit of $(S_t)_{t\geq0}$ is bounded.  A bounded subset cannot be dense in the unbounded normed space $Y$. Therefore, $(S_t)_{t\geq0}$ is not hypercyclic.

If $\gamma>0$.
Let $g\in Y$ be nonzero. Then
$$\|S_tg\|_Y
=e^{\gamma t}\|g\|_Y
\geq\|g\|_Y>0
\qquad(t\geq0).$$
Consequently, the open ball
$$B_Y\left(0,\frac{\|g\|_Y}{2}\right)$$
does not intersect the orbit
$\{S_tg:t\geq0\}$. Hence this orbit is not dense in $Y$.
The orbit of the zero vector is also not dense. Therefore, $(S_t)_{t\geq0}$ is not hypercyclic when
$\gamma>0$.

Combining the two cases, we conclude that $(S_t)_{t\geq0}$
is not hypercyclic for any $\gamma\in\mathbb{R}$.
By the factor relation $PT_t=S_tP$ and the surjectivity of $P$, $(T_t)_{t\geq0}$
is not hypercyclic on $X$, hence $(T_t)_{t\geq0}$ is not Devaney chaotic for any
$c\in\mathbb{R}$.
This concludes the proof.

\end{proof}

The preceding theorem gives the following corollaries.

\begin{corollary}\label{dcc1}
Let $a<0$, $b>-a$, and $X=L^p([0,+\infty),\mathbb{C})$.
Then the system \eqref{eq:cauchy} is not hypercyclic on $X$. Consequently,
it is not Devaney chaotic for any $c\in\mathbb{R}$.
\end{corollary}

\begin{corollary}\label{dcc20}
Let $a<0$, $0\le b\le -a$,and $X=L^p([0,+\infty),\mathbb{C})$.
Then the system \eqref{eq:cauchy} is not hypercyclic on $X$. Consequently,
it is not Devaney chaotic for any $c\in\mathbb{R}$.
\end{corollary}

\begin{remark}
For a prescribed invariant interval $I$ and the corresponding state space $X=L^p(I,\mathbb C)$, let \((T_t)_{t\geq0}\) be the $C_0$-semigroup associated with system \eqref{eq:cauchy}. It should be emphasized that Devaney chaos of the system \eqref{eq:cauchy} depends essentially on the choice of the state space and does not necessarily extend to a larger interval.  In particular, by Theorem \ref{th31} and Theorem \ref{th32}, when $a<0$ and $b=-a$ ($b=0$, $0<b<-a$, respectively), the system \eqref{eq:cauchy} is Devaney chaotic on $L^p([0,1],\mathbb C)$ ($(L^p([0,1],\mathbb C)$, $L^p([-\frac{b}{a},1],\mathbb{C})$, respectively) if and only if \(c>a/p\). However, by Corollary \ref{dcc20}, the corresponding semigroup on \(L^p([0,+\infty),\mathbb C)\) is never hypercyclic, regardless of the value of \(c\). Consequently, Devaney chaos on a finite invariant interval does not imply Devaney chaos on the entire positive half-line.

\end{remark}

\begin{theorem}
\label{thm:case4}
Let $a>0$, $b\geq0$, and $X=L^p([0,+\infty),\mathbb C)$.
Then the following statements hold:

  (i) If $b>0$, then  the system \eqref{eq:cauchy} is Devaney chaotic on $X$
    if and only if $c>\frac{a}{p}$.
   
 (ii) If $b=0$, then the system \eqref{eq:cauchy} is not hypercyclic for any
    $c\in\mathbb R$ and, consequently, is not Devaney chaotic for any
    $c\in\mathbb R$.

\end{theorem}

\begin{proof}
(i) Suppose that $b>0$. By \eqref{eq:solution} and \eqref{eq:semi}, the characteristic formula of \eqref{eq:cauchy} gives
\begin{equation}\label{eq:case4-solution}
(T_t\varphi)(x)
=
e^{ct}\varphi\left(
e^{at}x+\frac{b}{a}(e^{at}-1)
\right),
\qquad x,t\geq0.
\end{equation}
Let
$$x(s)=\frac{b}{a}(e^{as}-1),
\qquad s\geq0.$$
Since $a>0$ and $b>0$, the function $x(s)$ is a strictly increasing
bijection from $[0,+\infty)$ onto itself. Its derivative is
$$x'(s)=be^{as}.$$
Moreover,
\begin{equation}\label{eq:case4-flow}
e^{at}x(s)+\frac{b}{a}(e^{at}-1)
=
\frac{b}{a}(e^{a(s+t)}-1)
=
x(s+t).
\end{equation}
Now, define the linear operator
$$U:X\longrightarrow L^p([0,+\infty),\mathbb C)$$
by
\begin{equation}\label{eq:case4-isometry}
(U\varphi)(s)
=
b^{1/p}e^{as/p}
\varphi\left(\frac{b}{a}(e^{as}-1)\right).
\end{equation}
Changing variables from $s$ to $x=x(s)$, we obtain
\begin{align*}
\|U\varphi\|_p^p
&=
\int_0^{+\infty}
b e^{as}
\left|
\varphi\left(\frac{b}{a}(e^{as}-1)\right)
\right|^p\,ds\\
&=
\int_0^{+\infty}|\varphi(x)|^p\,dx\\
&=\|\varphi\|_p^p.
\end{align*}
Hence $U$ is an isometric isomorphism from $X$ to itself.

For $g=U\varphi$, equations \eqref{eq:case4-solution} and
\eqref{eq:case4-flow} yield
\begin{align*}
(UT_t\varphi)(s)
&=
b^{1/p}e^{as/p}
e^{ct}\varphi(x(s+t))\\
&=
e^{(c-a/p)t}
b^{1/p}e^{a(s+t)/p}\varphi(x(s+t))\\
&=
e^{(c-a/p)t}g(s+t).
\end{align*}
Consequently,
\begin{equation}\label{eq:case4-conjugacy}
UT_tU^{-1}g(s)
=
e^{(c-a/p)t}g(s+t).
\end{equation}

Denote
$$\gamma=c-\frac ap.$$
It follows from \eqref{eq:case4-conjugacy} that $(T_t)_{t\geq0}$
is topologically conjugate to the weighted translation semigroup
$$(W_tg)(s)=e^{\gamma t}g(s+t)$$
on $L^p([0,+\infty),\mathbb C)$.

We now apply Theorem \ref{thm:weighted} to obtain the result.
For this end, take the weight
$$\nu(s)=e^{-\gamma s},\qquad s\geq0,$$
and the weighted space
$$Y=L^p_\nu([0,+\infty),\mathbb C),
\qquad
\|h\|_{p,\nu}^p
=
\int_0^{+\infty} |h(s)\nu(s)|^p\,ds.$$
Define
$$(\Psi g)(s)=e^{\gamma s}g(s).$$
Then $\Psi$ is an isometric isomorphism from
$L^p([0,+\infty),\mathbb C)$ onto $Y$, since
$$\|\Psi g\|_{p,\nu}^p
=
\int_0^{+\infty}
|e^{\gamma s}g(s)|^p e^{-p\gamma s}ds
=
\int_0^{+\infty}
|g(s)|^pds
=
\|g\|_p^p.$$
Let $(S_t h)(s)=h(s+t)$  denote the translation semigroup on $Y$.
Then
$$S_t\Psi g(s)
=
e^{\gamma(s+t)}g(s+t)
=
\Psi W_tg(s).$$
Thus $(W_t)_{t\geq0}$ and $(S_t)_{t\geq0}$ are topologically conjugate.

Theorem  \ref{thm:weighted} states that the translation semigroup $(S_t)_{t\geq0}$ is
Devaney chaotic if and only if, for every $\varepsilon>0$ and
$\delta>0$, there exists $\ell>0$ such that
\begin{equation}\label{eq:case4-criterion}
\sum_{n=1}^{+\infty}\nu(\delta+n\ell)^p<\varepsilon.
\end{equation}

Suppose first that $\gamma>0$. Then
$$\sum_{n=1}^{+\infty}\nu(\delta+n\ell)^p=
\sum_{n=1}^{+\infty}
e^{-p\gamma(\delta+n\ell)}=
e^{-p\gamma\delta}
\frac{e^{-p\gamma\ell}}{1-e^{-p\gamma\ell}}.$$
For any fixed $\delta>0$, the last expression tends to zero
as $\ell\to+\infty$. Thus \eqref{eq:case4-criterion} holds for every
$\varepsilon>0$ and $\delta>0$. According to Theorem  \ref{thm:weighted}, $(S_t)_{t\geq0}$,
and therefore $(W_t)_{t\geq0}$ and $(T_t)_{t\geq0}$, is Devaney chaotic.

Conversely, suppose that $\gamma\leq0$. If $\gamma=0$, then
$\nu(\delta+n\ell)=1$
for all $n\geq1$, thus the series in \eqref{eq:case4-criterion}
is divergent. If $\gamma<0$, then
$$\nu(\delta+n\ell)=e^{-p\gamma(\delta+n\ell)}\to+\infty$$
as $n\to+\infty$, and the series again diverges. Therefore, if $\gamma\leq0$, there exist $\varepsilon=\delta=1$ such that for any $\ell>0$, 
\begin{equation*}
\sum_{n=1}^{+\infty}\nu(\delta+n\ell)^p=\sum_{n=1}^{+\infty}\nu(1+n\ell)^p\ge1.
\end{equation*}
Thus by Theorem  \ref{thm:weighted},  $(S_t)_{t\geq0}$ is not
Devaney chaotic. Consequently, neither $(W_t)_{t\geq0}$ nor $(T_t)_{t\geq0}$ is
Devaney chaotic.

(ii)  Suppose that $b=0$. Formula \eqref{eq:case4-solution} reduces to
$$(T_t\varphi)(x)=e^{ct}\varphi(e^{at}x).$$
A change of variables $y=e^{at}x$ gives
$$\|T_t\varphi\|_p^p=
e^{pct}\int_0^{+\infty}|\varphi(e^{at}x)|^p\,dx=
e^{(pc-a)t}\int_0^{+\infty}|\varphi(y)|^p\,dy.$$
Therefore,
\begin{equation}\label{eq:case4-dilation-norm}
\|T_t\varphi\|_p
=
e^{(c-a/p)t}\|\varphi\|_p.
\end{equation}

Denote $\gamma=c-a/p$. Similar arguments as in the proof of Theorem \ref{thm:nonchaos-halfline}. If $\gamma<0$, every orbit converges to zero
in norm. If $\gamma=0$, every orbit of a nonzero vector remains on
a fixed norm sphere. If $\gamma>0$, the orbit of every nonzero
vector stays at distance at least $\|\varphi\|_p>0$ from the origin.
In each case, no orbit can be dense in $X$.
Thus $(T_t)_{t\geq0}$ is not hypercyclic for any $c\in\mathbb R$,
and hence is not Devaney chaotic.

The proof is complete.
\end{proof}

\begin{remark}
Now we can establish the necessary and
sufficient conditions for the existence of chaos on the positive half-line (right half-lines in general).

By (\ref{cha}),
\begin{equation*}
 F_t(x)=\begin{cases}
 e^{at}x+\dfrac ba(e^{at}-1),&a\neq0,\\[2mm]
 x+bt,&a=0.
 \end{cases}
\end{equation*}

For the characteristic formula to define a $C_0$-semigroup on
$L^p([0,+\infty),\mathbb{C})$, it is necessary that
$F_t([0,+\infty))
\subseteq [0,+\infty)$ for all $t\geq0$.
If $a\neq 0$. Then $F_t(0)=\frac {b}{a}(e^{at}-1)$. Hence
$F_t(0)\ge 0$
if and only if
$b\ge 0$.
If $a=0$. Then $F_t(0)=bt$. Hence
$F_t(0)\ge 0$
if and only if
$b\ge 0$.
Therefore, a necessary condition for Devaney chaos on $L^p([0,+\infty),\mathbb{C})$ is
$b\ge 0$. 
Hence, Theorem \ref{thm:case4}, Theorem \ref{th33} and Theorem \ref{thm:nonchaos-halfline} reduce to the following result.

\end{remark}

\begin{corollary}\label{dcc2}
Let $X=L^p([0,+\infty),\mathbb{C})$.
Then the system \eqref{eq:cauchy} is Devaney chaotic on $X$
    if and only if $a\ge 0$, $b>0$ and $c>\frac{a}{p}$.
\end{corollary}

Further, we have the following corollary.

\begin{corollary}\label{dcc+}
Let $X=L^p([\alpha,+\infty),\mathbb{C})$, where $\alpha\in\mathbb R$.
Then the system \eqref{eq:cauchy} is Devaney chaotic on $X$
    if and only if $a\ge 0$, $a\alpha+b>0$ and $c>\frac{a}{p}$.

\end{corollary}

\begin{proof}
We reduce the problem on $[\alpha,+\infty)$ to $[0,+\infty)$ by  translating the spatial variable.

Define
$J:X\longrightarrow X_0$ by $(Jf)(y)=f(y+\alpha)$,
where
$X_0=L^p([0,+\infty),\mathbb C)$.
For every $f\in X$, a change of variables yields
$$\|Jf\|_{X_0}^p=\int_0^{+\infty} |f(y+\alpha)|^p\,dy=\int_\alpha^{+\infty} |f(x)|^p\,dx=\|f\|_{X}^p.$$

Besides, $J$ is surjective, and the inverse
$(J^{-1}g)(x)=g(x-\alpha)$.
Thus, $J$ is an isometric isomorphism.

Let
$$v(y,t)=u(y+\alpha,t),\qquad y\ge0.$$
Since
$v_t(y,t)=u_t(y+\alpha,t)$ and $v_y(y,t)=u_x(y+\alpha,t)$,
equation \eqref{eq:cauchy} becomes

\begin{equation}\label{right}
\begin{cases}
v_t(y,t)=(ay+b_\alpha)v_y(y,t)+cv(y,t), & y\ge0,\ t\ge0,\\
v(y,0)=\varphi(y+\alpha), & y\ge0,
\end{cases}
\end{equation}
where $b_\alpha=a\alpha+b$.

Let $(T_t)_{t\ge0}$ and $(T_t')_{t\ge0}$ be the solution
$C_0$-semigroup of this translated problem on $X$ and $X_0$ respectively.
By the definitions of the two solution semigroups,
we have
$JT_t=T_t'J$, which shows that the two semigroups are topologically conjugate.
In particular, one is Devaney chaotic if and only if the
other is Devaney chaotic. By Corollary \ref{dcc2}, the  $C_0$-semigroup $T_t'$ is Devaney chaotic on $X_0$ if and only if $a\ge 0$, $b_\alpha>0$ and $c>\frac{a}{p}$, that is, $a\ge 0$, $a\alpha+b>0$ and $c>\frac{a}{p}$. Therefore, the system \eqref{eq:cauchy} is Devaney chaotic on $X$
    if and only if $a\ge 0$, $a\alpha+b>0$ and $c>\frac{a}{p}$.
\end{proof}

\section{Devaney Chaos for Arbitrary Real Coefficients on the General Intervals}

In this section, we further investigate Devaney chaos of system \eqref{eq:cauchy} with arbitrary real coefficients and the more general intervals, including the whole real line, finite intervals, and half-lines.

We consider the Cauchy problem
\begin{equation}\label{eq:main-pde}
\begin{cases}
 u_t(x,t)=(ax+b)u_x(x,t)+cu(x,t),& t\geq0,\ x\in I,\\
 u(x,0)=\varphi(x),&x\in I,
\end{cases}
\end{equation}
where $a,b,c\in\mathbb R$ and $I=\mathbb R$ ($I=(-\infty,0]$, $I=[\alpha,\beta]$, respectively).

For $a\neq 0$, set
$$r=-\frac{b}{a}.$$
The solution semigroup of \eqref{eq:main-pde} is given by
\begin{equation}\label{eq:general-solution}
(T_t\varphi)(x)
=
e^{ct}\varphi\left(r+e^{at}(x-r)\right),
\qquad t\geq0.
\end{equation}
For $a=0$, the solution semigroup generated by
\eqref{eq:main-pde} is
\begin{equation}\label{eq:a-zero-solution}
(T_t\varphi)(x)=e^{ct}\varphi(x+bt).
\end{equation}

We first consider Devaney chaos on the whole real line.

\begin{theorem}
\label{thm:whole-line}
Let
$X=L^p(\mathbb R,\mathbb C)$.
Then the system  \eqref{eq:main-pde} is not hypercyclic for any $a,b,c\in\mathbb R$ and, hence it is not Devaney chaotic for any $a,b,c\in\mathbb R$.

\end{theorem}

\begin{proof}
Suppose first that $a\neq0$. Formula \eqref{eq:general-solution} yields
$$(T_t\varphi)(x)
=
e^{ct}\varphi\left(
e^{at}x+\frac{b}{a}(e^{at}-1)
\right).
$$
The characteristic map
$$F_t(x)=e^{at}x+\frac{b}{a}(e^{at}-1)$$
is a bijection from $\mathbb R$ to itself. Hence, by the change of variables
$$y=F_t(x), dy=e^{at}dx,$$
we obtain

$$\|T_t\varphi\|_p^p=
e^{pct}
\int_{\mathbb R}
\left|
\varphi(F_t(x))
\right|^pdx \notag=
e^{(pc-a)t}
\int_{\mathbb R}|\varphi(y)|^pdy \notag=
e^{(pc-a)t}\|\varphi\|_p^p.$$
Hence,
$$\|T_t\varphi\|_p=e^{(c-a/p)t}\|\varphi\|_p.$$
Denote
$$
\gamma=c-\frac ap.
$$

If $\gamma<0$, then $\|T_t\varphi\|_p\longrightarrow0$ as $t\to+\infty$. 
Thus each orbit is bounded and cannot be dense in the unbounded space $X$.

If $\gamma=0$, then
$\|T_t\varphi\|_p=\|\varphi\|_p$
for all $t\geq0$. Hence, for $\varphi\neq0$, the orbit is contained in the sphere
$\{f\in X:\|f\|_p=\|\varphi\|_p\}$,
and therefore cannot be dense in $X$.

If $\gamma>0$, then, for every $\varphi\neq0$, we have
$$\|T_t\varphi\|_p
=
e^{\gamma t}\|\varphi\|_p
\geq
\|\varphi\|_p>0.$$
Thus
$
0\notin
\overline{\{T_t\varphi:t\geq0\}}$,
which shows that the orbit cannot be dense in $X$. The zero vector clearly has a non-dense orbit.

Therefore, $(T_t)_{t\geq0}$ is not hypercyclic for any $b,c\in\mathbb R$.

If $a=0$, then
$$(T_t\varphi)(x)=e^{ct}\varphi(x+bt).$$
Since translations  preserve the $L^p(\mathbb R)$  norm,
$$\|T_t\varphi\|_p^p=
e^{pct}
\int_{\mathbb R}|\varphi(x+bt)|^p\,dx =
e^{pct}\|\varphi\|_p^p.$$
Hence
$\|T_t\varphi\|_p=e^{ct}\|\varphi\|_p.$
The same  norm argument shows that no orbit of
$(T_t)_{t\geq0}$ can be dense in $X$.

Thus $(T_t)_{t\geq0}$ is never hypercyclic and hence never Devaney chaotic for any $a,b,c\in\mathbb R$.

\end{proof}

Before proving the  existence of Devaney chaos on a finite interval,  we provide the following
theorem.
\begin{theorem}\label{thm:direct_sum_mixing_chaos}
Let $\gamma>0$,
$Y=L^p([0,+\infty),\mathbb C)$, and $Z=Y\oplus_p Y$,
where
$$\|(f,g)\|_Z
=\bigl(\|f\|_p^p+\|g\|_p^p\bigr)^{1/p}.$$
For $t\ge0$, define $W_t:Z\to Z$ by
$W_t(f,g)(s)
=\bigl(e^{\gamma t}f(s+t),
       e^{\gamma t}g(s+t)\bigr)$.
Then the $C_0$-semigroup $(W_t)_{t\ge0}$ is topologically mixing and has a dense set of
periodic points. Consequently, it is
Devaney chaotic.
\end{theorem}

\begin{proof}

We first show that $(W_t)_{t\ge0}$ is topologically
mixing. Let $U,V$ be arbitrary nonempty open subsets
of $Z$. Since compactly supported functions are dense in
$L^p([0,+\infty),\mathbb C)$, there exist
$F=(f_1,f_2)\in U$ and $G=(g_1,g_2)\in V$
such that all four component functions have compact
support. Choose $L>0$ such that
$$\operatorname{supp}f_j,\,
\operatorname{supp}g_j\subseteq[0,L],
\qquad j=1,2.$$
For $t>L$, define $H_t=(h_{1,t},h_{2,t})\in Z$ by
$$h_{j,t}(s)
=f_j(s)+e^{-\gamma t}g_j(s-t)
\mathbf{1}_{[t,+\infty)}(s),
\quad s\ge0, j=1,2,$$
where the translated term is understood to vanish for
$s<t$. Since $t>L$, the supports of $f_j(s)$ and
$g_j(s-t)\mathbf{1}_{[t,+\infty)}$ are disjoint.
Consequently,
$$\|H_t-F\|_Z^p=\sum_{j=1}^2
  \left\|e^{-\gamma t}
  g_j(s-t)\mathbf{1}_{[t,+\infty)}
  \right\|_p^p=e^{-p\gamma t}
  \sum_{j=1}^2\|g_j\|_p^p=e^{-p\gamma t}\|G\|_Z^p.$$
Hence,
$$\|H_t-F\|_Z=e^{-\gamma t}\|G\|_Z
\longrightarrow0
\qquad(t\to+\infty).$$
Since $U$ is open and $F\in U$,
$H_t\in U$ for all sufficiently large $t$. Moreover, for every $s\ge0$ and $j=1,2$, we obtain
$f_j(s+t)=0$, since $t>L$. Therefore,
$$
(W_tH_t)_j(s)=e^{\gamma t}h_{j,t}(s+t)=e^{\gamma t}
  e^{-\gamma t}g_j(s)=g_j(s).$$
Thus
$$W_tH_t=G\in V,$$
which implies
$$W_t(U)\cap V\ne\varnothing$$
for every sufficiently large \(t\). Therefore, $(W_t)_{t\ge0}$ is topologically mixing.

Next we claim that the periodic points of $(W_t)_{t\ge0}$
are dense in $Z$. Let $(F,G)\in Z$ and  $\varepsilon>0$.
Take compactly supported functions $F_0,G_0\in Y$
such that
$\|F-F_0\|_p<\frac{\varepsilon}{4}$ and $\|G-G_0\|_p<\frac{\varepsilon}{4}$.
Choose \(L>0\) such that
$\operatorname{supp}F_0\cup
\operatorname{supp}G_0\subseteq[0,L]$.
For any $\tau>L$ and any compactly supported function
$Q\in\{F_0,G_0\}$, define $Q_\tau$ on
$[0,+\infty)$ as follows:
$$Q_\tau(s+n\tau)
=e^{-\gamma n\tau}Q(s),
\qquad
0\le s<\tau,\quad n\in\mathbb N,$$
$Q_\tau$ is identified almost everywhere on
$[0,+\infty)$.

By construction, $Q_\tau(s+\tau)=e^{-\gamma\tau}Q_\tau(s)$
for almost every $s\ge0$.
It follows that
$$(W_\tau Q_\tau)(s)=e^{\gamma\tau}Q_\tau(s+\tau)=Q_\tau(s)$$
for almost every $s\ge0$. Hence $Q_\tau$ is a
periodic point with period $\tau$.

Besides, $Q_\tau=Q$ on $[0,\tau)$.
The intervals $[n\tau,(n+1)\tau)$ are disjoint, hence
$$
\|Q_\tau-Q\|_p^p=\sum_{n=1}^{+\infty}
  e^{-p\gamma n\tau}\|Q\|_p^p=\frac{e^{-p\gamma\tau}}
        {1-e^{-p\gamma\tau}}\|Q\|_p^p.$$
Since $\gamma>0$, we have
$\|Q_\tau-Q\|_p\longrightarrow0$ as
$\tau\to+\infty$.
Take a large enough $\tau>L$ such that
$\|F_\tau-F_0\|_p<\frac{\varepsilon}{4}$ and $\|G_\tau-G_0\|_p<\frac{\varepsilon}{4}$.
The same $\tau$ is used for both components. Thus
$W_\tau(F_\tau,G_\tau)=(F_\tau,G_\tau)$.
Therefore $(F_\tau,G_\tau)$ is a periodic point of the
direct-sum semigroup.

By the triangle inequality, we have
$\|F_\tau-F\|_p<\frac{\varepsilon}{2}$ and $\|G_\tau-G\|_p<\frac{\varepsilon}{2}$.
Consequently,
$$
\|(F_\tau,G_\tau)-(F,G)\|_Z=\left(
\|F_\tau-F\|_p^p+
\|G_\tau-G\|_p^p
\right)^{1/p}<2^{1/p}\frac{\varepsilon}{2}
\le\varepsilon.$$
According to the arbitrariness of $(F,G)\in Z$ and $\varepsilon>0$, it follows that the periodic points are dense in $Z$.

Since $(W_t)_{t\ge0}$ is topologically mixing, it is
topologically transitive. By the fact that the space $Z$ is a separable
Banach space, the Birkhoff transitivity theorem
implies that the semigroup has a dense orbit.
Together with the density of periodic points, this implies that $(W_t)_{t\ge0}$ is
Devaney chaotic.
\end{proof}

\begin{theorem}
\label{thm:finite-interval}
Let
$X=L^p([\alpha,\beta],\mathbb C)$, where
$\alpha,\beta\in\mathbb{R}$ and $\alpha<\beta$.
Then the system \eqref{eq:cauchy} is Devaney chaotic on $X$ if and only if
$a<0,-\frac ba\in[\alpha,\beta]$ and
$c>\frac {a}{p}$.

\end{theorem}

\begin{proof}
Necessity.  The proof of necessity is  divided into two steps. 

Step 1.  We will see that $a<0$ and $-\frac ba\in[\alpha,\beta]$. Suppose first that $a\neq0$ and let
$r=-\frac ba$.
Then by (\ref{cha}),
$F_t(x)=r+e^{at}(x-r)$.
For the characteristic formula to define a $C_0$-semigroup on
$L^p([\alpha,\beta])$, it is necessary that
$F_t([\alpha,\beta])
\subseteq[\alpha,\beta]$ for all $t\geq0$.

Suppose that $a<0$. Since
$0<e^{at}\leq1$,
the point $F_t(x)$ lies on the line segment joining $x$ and $r$. Hence
$F_t([\alpha,\beta])
\subseteq[\alpha,\beta]$
if and only if
$r\in[\alpha,\beta]$.
Thus, for $a<0$, the interval is invariant precisely when
$-\frac ba\in[\alpha,\beta]$.

When $a>0$, then $e^{at}\rightarrow +\infty$ as $t\rightarrow +\infty$, hence $F_t([\alpha,\beta])
\not\subseteq[\alpha,\beta]$ for large enough $t$.

If $a=0$ and $b\neq0$, then
$F_t(x)=x+bt$. Again, with the similar argument, $F_t([\alpha,\beta])
\not\subseteq[\alpha,\beta]$ for large enough $t$.

Therefore, a necessary condition for Devaney chaos on a non-degenerate finite interval is
$a<0,-\frac ba\in[\alpha,\beta]$.

Step 2. We will show that $c>a/p$. Suppose that $a<0,-\frac ba\in[\alpha,\beta]$. We first consider the case $r=\alpha$ or $r=\beta$. Without loss of generality, let $r=\alpha$. Put
$L=\beta-\alpha$.
For $x\in[\alpha,\beta]$, write
$x=\alpha+Le^{-s}$ where $s\in[0,+\infty)$.
Then
$F_t(x)
=
\alpha+Le^{-(s-at)}$.
Define
$$(Uf)(s)
=
L^{1/p}e^{-s/p}
f(\alpha+Le^{-s}).$$
The change of variables $x=\alpha+Le^{-s}$ shows that $U$ is an isometric isomorphism from
$L^p([\alpha,\beta])$ onto $L^p([0,+\infty))$. Moreover,
$$UT_tU^{-1}g
=
e^{(c-a/p)t}g(s-at).$$
After the time rescaling $\tau=-at$, this is conjugate to the weighted translation semigroup
$$(W_\tau g)(s)
=
e^{\gamma\tau}g(s+\tau),
\qquad
\gamma=\frac{c-a/p}{-a}.$$

By the proof of Theorem \ref{thm:case4} (apply $(S_t)$ to $(W_\tau)$), the weighted translation semigroup $(W_\tau)_{\tau\geq0}$ on $L^p([0,+\infty))$ is Devaney chaotic if and only if $\gamma>0$. Therefore, $c-\frac ap>0$.

If $r\in(\alpha,\beta)$, the interval splits into the two invariant  subintervals
$[\alpha,r]$ and $[r,\beta]$.
The same logarithmic coordinate transformation on each side reduces the semigroup to a finite direct sum of weighted translation semigroups with weight exponent proportional to
$c-\frac ap$.
If
$c\leq\frac ap$,
each component has no dense orbit; consequently, neither does the full semigroup. In fact, by the proof of Theorem \ref{thm:nonchaos-halfline}, if the full semigroup had a dense orbit,
then, by projecting this orbit onto either
invariant component, the corresponding
restricted semigroup would also have a
dense orbit. This contradicts the
non-hypercyclicity of the corresponding
weighted translation semigroup. Hence
$c>\frac ap$ is necessary.

 Sufficiency.
Assume
$$a<0,\qquad
r=-\frac ba\in[\alpha,\beta],
\qquad
c>\frac ap.$$

When $r=\alpha$ or $r=\beta$, the isometric conjugacy constructed above transforms $(T_t)$ into a weighted translation semigroup
$$(W_\tau g)(s)=e^{\gamma\tau}g(s+\tau)$$
with
$$\gamma=\frac{c-a/p}{|a|}>0.$$
The weighted translation semigroup is Devaney chaotic. Since Devaney chaos is invariant under topological conjugacy, $(T_t)_{t\geq0}$ is Devaney chaotic.

If $r\in(\alpha,\beta)$, write
$$X=X_-\oplus X_+,$$
where
$$X_-=L^p([\alpha,r],\mathbb C),
\qquad
X_+=L^p([r,\beta],\mathbb C).$$
Both subspaces are invariant under $T_t$.

Applying the logarithmic coordinate transformation separately to the two sides gives a topological conjugacy between $(T_t)_{t\geq0}$ and the direct sum of two weighted translation semigroups having the same positive weight exponent
$$\gamma=\frac{c-a/p}{|a|}>0.$$
By Theorem \ref{thm:direct_sum_mixing_chaos}, the  the direct-sum semigroup is topologically mixing and has dense periodic points. These properties are preserved under the conjugacy. Hence $C_0$-semigroup $(T_t)_{t\geq0}$ is also Devaney chaotic.

Therefore,
$$a<0,\qquad
-\frac ba\in[\alpha,\beta],
\qquad
c>\frac ap$$
is sufficient for Devaney chaos.

\end{proof}

 Finally, we consider Devaney chaos on the negative half-line.

\begin{theorem}
\label{thm:negative-halfline}
Let $a,b,c\in\mathbb{R}$ and
$X_-=L^p((-\infty,0],\mathbb{C})$.
Then $(T_t)_{t\geq0}$ is a $C_0$-semigroup on $X_-$ if and only if $b\leq0$.
Moreover, whenever $b\leq0$,  the system \eqref{eq:cauchy} is Devaney chaotic on  $X_-$ if and
only if $a\geq0, b<0$, and $ c>\frac{a}{p}$.

\end{theorem}

\begin{proof}
We begin by determining when the characteristic flow leaves the negative half-line invariant.
If $a\neq0$, then the characteristic map is
$$F_t(x)=e^{at}x+\frac{b}{a}(e^{at}-1).$$
Since $e^{at}>0$, the mapping $x\to F_t(x)$ is
strictly increasing. Consequently, $F_t((-\infty,0])\subseteq(-\infty,0]$ if and only if
$F_t(0)=\frac{b}{a}(e^{at}-1)\leq0$ for every $t\geq0$. Note that $\frac{e^{at}-1}{a}>0$ for all $t>0$ and $\frac{e^{at}-1}{a}=0$ for  $t=0$. Hence $F_t(0)=\frac{b}{a}(e^{at}-1)\leq0$ is equivalent to $b\leq0$.

When $a=0$, we have $F_t(x)=x+bt$. It is clear that $F_t((-\infty,0])\subseteq(-\infty,0]$ for every $t\geq0$ if and only if $b\leq0$.

Therefore, the characteristic formula defines operators
on the entire negative half-line when $b\leq0$.

We next use reflection to conjugate this semigroup to one acting on the positive half-line.
Let
$X_+=L^p([0,+\infty),\mathbb{C})$,
and define the reflection operator
$U:X_-\longrightarrow X_+$ by $(U\varphi)(y)=\varphi(-y)$.
For every $\varphi\in X_-$, we have
$$\|U\varphi\|_{X_+}^p=\int_0^{+\infty}|\varphi(-y)|^p\,dy=\int_{-\infty}^0|\varphi(x)|^p\,dx=\|\varphi\|_{X_-}^p.$$
Thus $U$ is a surjective linear isometry with inverse
$(U^{-1}g)(x)=g(-x)$.

Define
$$V_t=UT_tU^{-1},
\qquad t\geq0.$$
For $g\in X_+$ and $y\geq0$, the definition of $V_t$ yields
\begin{equation*}
\begin{aligned}
(V_tg)(y)&=(UT_tU^{-1}g)(y)\\
&=(T_tU^{-1}g)(-y)\\
&=e^{ct}(U^{-1}g)(F_t(-y))\\
&=e^{ct}g(-F_t(-y)).
\end{aligned}
\end{equation*}
If $a\neq0$, then
$$-F_t(-y)=-\left[
-e^{at}y+\frac{b}{a}(e^{at}-1)
\right]=e^{at}y-\frac{b}{a}(e^{at}-1).$$
If $a=0$, then
$$-F_t(-y)=y-bt.$$
Therefore,
\begin{equation}\label{eq:reflected-semigroup}
(V_tg)(y)=e^{ct}g(G_t(y)),
\end{equation}
where
\begin{equation*}
G_t(y)=
\begin{cases}
e^{at}y+\dfrac{-b}{a}(e^{at}-1),&a\neq0,\\[2mm]
y-bt,&a=0.
\end{cases}
\end{equation*}
Thus $(V_t)_{t\geq0}$ is the solution semigroup on the positive half-line associated with the Cauchy
problem
\begin{equation}\label{eq:reflected-pde}
\begin{cases}
 v_t(y,t)=(ay-b)v_y(y,t)+cv(y,t),& y\geq0,\ t\geq0,\\
 v(y,0)=\varphi(-y),&y\geq0,
\end{cases}
\end{equation}
The reflection leaves $a$ and $c$  unchanged and replaces $b$ with $-b$.

By Corollary \ref{dcc2}, the system \eqref{eq:reflected-pde} 
is Devaney chaotic on $L^p([0,+\infty),\mathbb{C})$ if and only if
$a\geq0, -b>0$, and $ c>\frac{a}{p}$.

Since $U$ is a bounded linear isomorphism with bounded
inverse and
$$V_t=UT_tU^{-1},
\qquad t\geq0,$$
the semigroups $(T_t)_{t\geq0}$ and $(V_t)_{t\geq0}$
are topologically conjugate. Therefore, $(T_t)_{t\geq0}$ is Devaney chaotic on $X_-$
if and only if $(V_t)_{t\geq0}$ is Devaney chaotic on
$X_+$.

Therefore, the system \eqref{eq:cauchy} is Devaney chaotic on  $X_-$ if and
only if $a\geq0, b<0$, and $ c>\frac{a}{p}$.

\end{proof}

The result above can also extends to translated left half-lines. 
\begin{corollary}
Let $X=L^p((-\infty,\alpha],\mathbb{C})$, where $\alpha\in\mathbb R$.
Then the system \eqref{eq:cauchy} is Devaney chaotic on $X$
    if and only if $a\ge 0$, $a\alpha+b<0$ and $c>\frac{a}{p}$.

\end{corollary}
\begin{proof}

With the similar argument of Theorem \ref{thm:negative-halfline} and Corollary \ref{dcc+}, one can get the result.
\end{proof}

\section{Discussion and Conclusions}

This paper studies the Devaney chaos associated with the Cauchy problem for the one-dimensional  linear transport equations and establishes rigorous criteria for the existence of Devaney chaos, demonstrating that chaotic behavior depends essentially on both the coefficients and the spatial domain. Section 3 provides rigorous criteria for parameter regimes not fully resolved analytically in Zhu and Yang \cite{a8}. Furthermore, Section 4 extends the investigation to arbitrary real coefficients and arbitrary intervals.

The results of Section 3 can be collected as follows:
\begin{center}
\begin{tabular}{@{}lll@{}}
\toprule
Parameter regime & State space & Devaney chaos\\
\midrule
$a<0$, $b>-a$ & $L^p([0,-b/a])$ & iff $c>a/p$\\
$a<0$, $b>-a$ & $L^p([0,+\infty))$ & never\\
$a>0$, $b>0$ & $L^p([0,+\infty))$ & iff $c>a/p$\\
$a>0$, $b=0$ & $L^p([0,+\infty))$ & never\\
\bottomrule
\end{tabular}
\end{center}
Notice that the results in \cite{a8} are:
\begin{center}
\begin{tabular}{@{}lll@{}}
\toprule
Parameter regime & State space & Devaney chaos\\
\midrule
$a<0$, $b=0$ (or $b=-a$) & $L^p([0,1])$ & iff $c>a/p$\\
$a<0$, $0<b<-a$ & $L^p([-b/a,1])$ & iff $c>a/p$\\
$a=0$, $b>0$ & $L^p([0,+\infty))$ & iff $c>0$\\
\bottomrule
\end{tabular}
\end{center}
However, for $X=L^p([0,+\infty),\mathbb{C})$, Corollary \ref{dcc20} shows that the system \eqref{eq:cauchy} is not Devaney chaotic on $X$ if $a<0,0\le b\le -a$.

Combining the above results, we have that for $X=L^p([0,+\infty),\mathbb{C})$, 
$$ \text{the system \eqref{eq:cauchy} is Devaney chaotic on $X$ if and only if }  a\ge 0, b>0,c>\frac{a}{p}.$$
Similarly, Theorem
\ref{thm:negative-halfline} yields the
corresponding criterion on the negative
half-line. We obtain that for $X=L^p((-\infty,0],\mathbb{C})$, 
$$ \text{the system \eqref{eq:cauchy} is Devaney chaotic on $X$ if and only if }   a\ge 0, b<0,c>\frac{a}{p}.$$

Moreover, from Theorem \ref{thm:whole-line} and Theorem \ref{thm:finite-interval}, for general $a,b,c$ and $I$, we obtain that 
for $X=L^p(\mathbb R,\mathbb C)$,
$$ \text{the system \eqref{eq:cauchy} is not Devaney chaotic on $X$} $$
and that for $X=L^p([\alpha,\beta],\mathbb C)$, 
$$ \text{the system \eqref{eq:cauchy} is Devaney chaotic on $X$ if and only if }   a<0,-\frac ba\in[\alpha,\beta],
c>\frac {a}{p}.$$

In summary,  the coefficients and the choice of spatial domain jointly determine the occurrence of Devaney chaos in system \eqref{eq:cauchy}. Note that if the spatial
domain $I$ is a closed interval, then $I$ is one of the following four forms:
$I=\mathbb R,[\alpha,\beta],[\alpha,+\infty),\text{or}
(-\infty,\alpha]$. Therefore, these results can be unified  as follows: let $X=L^p(I,\mathbb C)$, where $I$ is a  closed interval and $1\leq p<+\infty$, then the system \eqref{eq:cauchy} is Devaney chaotic on $X$ if and only if  one of the following three conditions is satisfied:

$(C1) \quad I=[\alpha,\beta],\quad a<0,\quad -\frac ba\in[\alpha,\beta], \quad c>\frac ap$;

$(C2) \quad I=[\alpha,+\infty),\quad a\ge 0,\quad a\alpha+b>0, \quad c>\frac ap$;

$(C3) \quad I=(-\infty,\alpha],\quad a\ge 0,\quad a\alpha+b<0, \quad c>\frac ap$.

The results of this paper contribute to the understanding of chaotic dynamics in one-dimensional linear transport equations and provide a foundation for further investigations. Future work will focus on extending the present analysis to  multi-dimensional linear transport equations, exploring chaotic dynamics in nonlinear transport equations, and investigating chaos in coupled evolution systems.

\end{document}